\documentclass[11pt]{article}

\usepackage[dvipsnames]{xcolor}
\usepackage{amsmath, amsthm, amssymb, amsfonts, url, booktabs, tikz, setspace, fancyhdr, bm}
\usepackage[margin=0.9in]{geometry}
\usepackage[shortlabels]{enumitem}
\usepackage[english]{babel}
\usepackage[babel]{microtype}
\usepackage{comment}
\usepackage{bbm}
\usepackage{csquotes}
\usepackage{graphicx}
\usepackage{float}
\usepackage{soul}
\usepackage{mathtools}
\usepackage[normalem]{ulem}
\usepackage{titlesec}
\usepackage{hyperref}
\usepackage[capitalise]{cleveref}

\usetikzlibrary{
    positioning,
    arrows.meta,
    shapes.geometric,
    decorations.pathmorphing,
    decorations.pathreplacing,
    fit,
    backgrounds
}

\titlespacing*{\section}
  {0pt}{2.5ex plus .5ex minus .2ex}{1.2ex plus .2ex}

\titlespacing*{\subsection}
  {0pt}{2ex plus .4ex minus .2ex}{0.8ex plus .2ex}

\counterwithin{figure}{section}
\numberwithin{equation}{section}

\newtheorem{theorem}{Theorem}[section]

\newtheorem{lemma}[theorem]{Lemma}

\newtheorem{claim}[theorem]{Claim}
\newtheorem*{claim*}{Claim}

\newcounter{claimproof}

\theoremstyle{definition}

\newtheorem*{defn-non}{Definition}

\newlist{Case}{enumerate}{2}
\setlist[Case,1]{%
    label={\bfseries Case \arabic*.},
    labelindent=1em,
    labelwidth=1.3cm,
    labelsep*=1em,
    leftmargin=!
}
\setlist[Case,2]{%
    label={\bfseries Subcase \arabic{Casei}.\arabic*.},
    labelindent=-1em,
    labelwidth=1.3cm,
    labelsep*=1em,
    leftmargin=!
}

\newcommand{\eps}{\varepsilon}

\newcommand{\one}{\mathbf{1}}

\DeclareMathOperator{\tr}{tr}

\crefname{theorem}{Theorem}{Theorems}
\Crefname{theorem}{Theorem}{Theorems}
\crefname{lemma}{Lemma}{Lemmas}
\Crefname{lemma}{Lemma}{Lemmas}
\crefname{conjecture}{Conjecture}{Conjectures}
\Crefname{conjecture}{Conjecture}{Conjectures}
\crefname{corollary}{Corollary}{Corollaries}
\Crefname{corollary}{Corollary}{Corollaries}
\crefname{proposition}{Proposition}{Propositions}
\Crefname{proposition}{Proposition}{Propositions}
\crefname{remark}{Remark}{Remarks}
\Crefname{remark}{Remark}{Remarks}
\crefname{claim}{Claim}{Claims}
\Crefname{claim}{Claim}{Claims}

\hypersetup{
  pdftitle={The Multicolour Induced Size-Ramsey Numbers of Paths and Even Cycles},
  pdfsubject={Induced size--Ramsey numbers of paths and even cycles},
  pdfkeywords={induced size--Ramsey number, path, even cycle, random walk}
}
\title{The Multicolour Induced Size--Ramsey Numbers\\
of Paths and Even Cycles}

\author{
Xiaolin Wang\thanks{Corresponding author. School of Mathematics and
Statistics, Fuzhou University, Fuzhou 350108, P.R. China
(Email: xiaolinw@fzu.edu.cn)}
\and
Guangmiao Yu\thanks{School of Mathematics and Statistics, Fuzhou
University, Fuzhou 350108, P.R. China
(Email: guangmiaoyu@163.com)}
}

\date{}

\begin{document}
\maketitle
\begin{abstract}
Recently, Wang and Wang determined the induced size--Ramsey
numbers of odd cycles, showing that
$\widehat R_{\mathrm{ind},k}(C_n)=e^{\Theta(k)}n$
for sufficiently large odd $n$ and resolving a conjecture of
Brada\v{c}, Dragani\'c and Sudakov.
This shows that the induced and ordinary size--Ramsey numbers
of odd cycles have the same exponential dependence on $k$.
In this paper, we prove that, for every $k\ge3$ and every
sufficiently large $n$,
\[
\widehat R_{\mathrm{ind},k}(P_n),
\ \widehat R_{\mathrm{ind},k}(C_{2n})
=\Theta\left(\frac{k^2(\log k)^2}{\log\log k}\right)n.
\]
Thus, compared with the ordinary size--Ramsey numbers
$\widehat R_k(P_n),\widehat R_k(C_{2n})=\Theta(k^2\log k)n$,
requiring induced copies of paths and even cycles leads to an additional factor of order $\log k/\log\log k$.

For the lower bound, we follow the strategy of Beke, Li and
Sahasrabudhe for $\widehat R_k(P_n)$.
For the upper bound, we use random walks to grow and close
an induced path, assigning weights to vertices and edges
to control edge losses during the construction.
\end{abstract}

\section{Introduction}

In this paper, we study the induced size--Ramsey numbers of paths and even cycles.
The $k$-colour size--Ramsey number of a graph $H$, denoted by
$\widehat R_k(H)$, is the minimum number of edges in a graph $G$ such that
every $k$-edge-colouring of $G$ contains a monochromatic copy of $H$.
A natural strengthening is obtained by requiring the monochromatic copy to
be induced in the host graph. The corresponding parameter, denoted by
$\widehat R_{\mathrm{ind},k}(H)$, is the minimum number of edges in a graph
$G$ such that every $k$-edge-colouring of $G$ contains a monochromatic copy
of $H$ which is induced in $G$.

Clearly, every induced monochromatic copy of $H$ is also a monochromatic copy, and hence
$
\widehat R_k(H)\le \widehat R_{\mathrm{ind},k}(H).
$
However, a monochromatic copy of $H$ need not be induced, since its vertices may span additional edges of any colour between pairs that are nonadjacent in $H$. Controlling these extra edges is a central difficulty in the induced setting. Moreover, unlike in the ordinary setting, adding edges to the host graph may destroy an induced copy.

The finiteness of the induced Ramsey number was proved independently by
Deuber, Erd\H{o}s, Hajnal and Pósa, and R\"odl~\cite{Deuber,EHP,Rodl}.
Paths and cycles are among the most basic examples. Write $P_n$ and $C_n$
for the path and cycle on $n$ vertices, respectively. For paths, a substantial
line of work has studied both the ordinary and induced size--Ramsey numbers;
see~\cite{Beck,DGK,DK,DP,DPnote,GH,HKL,Krivelevich}. In particular,
Beke, Li and Sahasrabudhe~\cite{BLS} recently proved
$\widehat R_k(P_n)=\Theta(k^2\log k)n$ whenever $n\ge200\log k$.

The ordinary size--Ramsey numbers of cycles are also well understood and,
somewhat surprisingly, exhibit rather different behaviour according to the
parity. For even cycles, a sequence of works
\cite{BDS,JKM,JM,WW} led to the sharp bound
$\widehat R_k(C_n)=\Theta(k^2\log k)n$ whenever $n\ge200\log k$. For odd cycles, the sharp bound
$\widehat R_k(C_n)=e^{\Theta(k)}n$ was established
in~\cite{BDS,JM} for sufficiently long odd $n$.

We now turn to the induced setting.
For cycles, Haxell, Kohayakawa and \L uczak~\cite{HKL} proved
$\widehat R_{\mathrm{ind},k}(C_n)=\Theta_k(n)$ for every fixed $k$
and sufficiently large $n$.
Their argument relies on the regularity lemma and therefore yields a
tower-type dependence on the number of colours. For paths, following a sequence of improvements~\cite{DGK,DK,HKL},
Gir\~ao and Hurley~\cite{GH} obtained
$\widehat R_{\mathrm{ind},k}(P_n)=O(k^2\log^3 k)n$.
For even cycles, Brada\v{c}, Dragani\'c and Sudakov~\cite{BDS}
obtained the polynomial upper bound
$\widehat R_{\mathrm{ind},k}(C_n)=O(k^{102})n$.
For odd cycles, Wang and Wang~\cite{WWodd} recently showed that
$\widehat R_{\mathrm{ind},k}(C_n)=e^{\Theta(k)}n$
for sufficiently large odd $n$, matching the exponential dependence
on $k$ in the ordinary setting and resolving a conjecture of
Brada\v{c}, Dragani\'c and Sudakov~\cite{BDS}.

Given that the induced and ordinary size--Ramsey numbers of odd cycles
have the same exponential dependence on $k$, it is natural to ask
whether the two parameters also have the same order of magnitude
for paths and even cycles.
In particular, Gir\~ao and Hurley~\cite[Conjecture~2.2]{GH}
conjectured that for every tree $T$ of maximum degree at most $\Delta$
and every $k\ge1$,
$
\widehat R_{\mathrm{ind},k}(T)
=O_\Delta(\widehat R_k(T)).
$ 

Our main result determines the induced size--Ramsey numbers of paths
and even cycles up to absolute constant factors, showing that
their induced and ordinary size--Ramsey numbers differ by a factor
of order $\log k/\log\log k$.
In particular, this disproves the conjecture of Gir\~ao and Hurley.

\begin{theorem}\label{thm:main}
For every integer $k\ge3$, there exists $n_0=n_0(k)$
such that every $n\ge n_0$ satisfies
\[
\widehat R_{\mathrm{ind},k}(P_n),
\ \widehat R_{\mathrm{ind},k}(C_{2n})
=\Theta\left(\frac{k^2(\log k)^2}{\log\log k}\right)n,
\]
where the implicit constants are absolute.
\end{theorem}
Although the bound in Theorem~\ref{thm:main} may look somewhat unusual,
its order can be understood heuristically.
Consider a random host graph $G(N,p)$ with $Np=\Theta(k\log k)$.
To extend a monochromatic induced path, the next vertex must avoid
almost all previous vertices, so the number of available choices is roughly
$
(\log k)(1-p)^n\approx(\log k)e^{-np}.
$
Thus the upper-bound construction suggests $np=O(\log\log k)$.
Conversely, when $np\gg\log\log k$, a random colouring typically
contains no monochromatic induced $P_n$, suggesting the same threshold
from the lower-bound side.
Hence the natural scale is $np=\Theta(\log\log k)$.
Since $N=\Theta(k\log k/p)$, this gives
\[
\Theta(N^2p)
=\Theta\left(\frac{k^2(\log k)^2}{p}\right)
=\Theta\left(\frac{nk^2(\log k)^2}{\log\log k}\right).
\]

In Section~2, we prove the lower bound, following the strategy
of Beke, Li and Sahasrabudhe~\cite{BLS} by repeatedly finding
a large subgraph of the uncoloured graph containing no copy
of $P_n$ induced in the host graph and assigning a new colour
to its edges.
In Section~3, we prove the upper bound using random walks
to grow and close an induced path, controlling edge losses
via vertex weights.
Each section begins with an overview of the proof.

\section{The lower bound}\label{sec:lower}

Beke, Li and Sahasrabudhe~\cite{BLS} obtained the lower bound
for $\widehat R_k(P_n)$ by repeatedly finding a large $P_n$-free
subgraph and assigning a new colour to its edges.
We follow the same strategy, repeatedly finding a large
subgraph of the uncoloured graph containing no copy of
$P_n$ induced in $G$ and assigning a new colour to its edges.

Throughout this section, fix an arbitrary host graph $G$.
An edge set $E\subseteq E(G)$ is called \emph{avoiding}
if no copy of $P_n$ induced in $G$ has all its edges in $E$.
Write $f(t)=t^2(\log t)^2/\log\log t$ for $t\ge3$.
The following lemma is the key ingredient, with $h$
playing the role of the number of colours.

\begin{lemma}\label{lem:extraction}
There exist absolute constant $\alpha>0$ and 
integer $h_0\ge3$ such that the following holds for all
integers $h\ge h_0$ and $n\ge\log h$.
Let  $F$ be a bipartite subgraph
of $G$ with $e(F)\le\alpha nf(h)$.
Then $F$ contains an avoiding edge set of size at least $e(F)/h$.
\end{lemma}

Let $q=\lfloor n/6\rfloor$.
The main idea in the proof of Lemma~\ref{lem:extraction}
is to find a bipartite subgraph of $F$ in which any two sets
of $q$ vertices from opposite parts have an edge between them.
This ensures that any copy of $P_n$ in this subgraph
has a chord in $G$.
Indeed, suppose that there is a copy of $P_n$ induced
in this subgraph.
Then it contains at least $3q$ vertices in each part.
Choose $q$ vertices from one part.
Since these vertices have at most $2q$ neighbours in
the other part of the path, we can find $q$ vertices
in the other part with no edges to the chosen vertices,
a contradiction.

To achieve this property while retaining enough edges,
we proceed in four steps.

First, we obtain a subgraph $H_0$ of $F$ with bipartition
$(X_0,Y_0)$, with suitable degree bounds and with $Y_0$ large.
Second, we sample a small subset $X_1\subseteq X_0$
such that a large subset $Y_1\subseteq Y_0$ consists of
vertices having sufficiently many neighbours in $X_1$.
The small size of $X_1$ limits the number of deletion
steps in the next stage, allowing us to retain many
vertices of $Y_1$.

Third, we pass to subsets $X_2\subseteq X_1$ and
$Y_2\subseteq Y_1$ satisfying the following property: for every $A\subseteq X_2$ of size $q$,
almost every vertex of $Y_2$ has a neighbour in $A$ in $H_0$.
The key observation is that whenever this property fails
for some set $A$, we can delete $A$ while retaining at least
a $(\log h)^{-6}$ fraction of the second part consisting
of vertices with no neighbours in $A$.
Since $X_1$ is small, repeating this process yields
the desired property while keeping $Y_2$ large
and preserving the degrees of its vertices.

Finally, using the property, we sample
a subset $B\subseteq Y_2$ so that $E(H_0[X_2\cup B])$
is avoiding.
The degree bounds obtained in the preceding steps
ensure that it is   large enough.

\begin{proof}[Proof of Lemma~\ref{lem:extraction}]
Choose $\alpha>0$ sufficiently small and then $h_0$
sufficiently large for all the estimates below to hold.
All asymptotic notation refers to $h\to\infty$,
and all implicit constants are absolute and independent of $\alpha$.
Fix $h$, $n$ and $G$ as in the statement.
\begin{claim}\label{E_0}
Suppose that every graph $F$ as in Lemma~\ref{lem:extraction}
with $e(F)>0$ contains a nonempty avoiding edge set $E_0$
satisfying $h|E_0|\ge e(F)-e(F-V(E_0))$.
Then Lemma~\ref{lem:extraction} holds.
\end{claim}
\begin{proof}
We induct on $e(F)$, the case $e(F)=0$ being trivial.
Let $E_0$ be an avoiding edge set as in the claim.
By induction, $F-V(E_0)$ contains an avoiding edge set $E_1$
of size at least $e(F-V(E_0))/h$.
As $V(E_0)\cap V(E_1)=\varnothing$, $E_0\cup E_1$
is avoiding and
$
h|E_0\cup E_1|
\ge e(F)-e(F-V(E_0))+e(F-V(E_0))
=e(F).
$
\end{proof}

By Claim~\ref{E_0}, given a graph $F$ as in
Lemma~\ref{lem:extraction} with $e(F)>0$, it suffices
to find a nonempty avoiding edge set $E_0$ satisfying
$h|E_0|\ge e(F)-e(F-V(E_0))$.
We may assume that $F$ has no isolated vertices and
that every avoiding edge set in $F$ has fewer than
$e(F)/h$ edges.

\smallskip\noindent\textbf{1. Degree bounds and a large part.}
Let $(X,Y)$ be a bipartition of $F$.
To control the degrees,
we first delete every vertex $v$ of $F$ with
$d_F(v)<h/16$ or $d_F(v)>4e(F)/(hn)$.
Let $H$ be the subgraph of the resulting graph
consisting of all edges $xy$ with $x\in X$, $y\in Y$
and $d_F(x)\ge d_F(y)$.
By symmetry, we may assume that $H$ contains at least
half of the edges remaining after the vertex deletion.
The choice of $H$ allows us to bound the sampling
probabilities of the neighbours of each $y\in Y$
from below in terms of $d_F(y)$.

We then delete every vertex $y$ of $H$ in $Y$
with $d_H(y)<d_F(y)/8$, and remove all isolated vertices.
Let $H_0$ be the resulting graph with bipartition
$(X_0,Y_0)$, where $X_0\subseteq X$ and $Y_0\subseteq Y$.

The following claim establishes properties of $H_0$.
Properties (1) and (2) facilitate the sampling
and the final edge count, while (3) ensures that
enough vertices survive sampling and cleaning.

\begin{claim}\label{H0}
(1) For every $y\in Y_0$, $d_{H_0}(y)\ge d_F(y)/8$.
(2) For every $v\in V(H_0)$, $h/16\le d_F(v)\le4e(F)/(hn)$.
(3) $|Y_0|\ge nh/16$.
\end{claim}
\begin{proof}
By construction, (1) and (2) hold.
To prove (3), we estimate the number of edges deleted
in the construction of $H_0$.

 Choosing one incident edge of $F$ for each $x\in X$
yields a star forest with all stars centred in $Y$, whose edge set
is avoiding. Hence $|X|<e(F)/h$, and similarly
$|Y|<e(F)/h$.
Thus deleting all vertices with degree less than $h/16$
removes fewer than $e(F)/8$ edges.

Deleting all vertices of degree greater than $4e(F)/(hn)$
removes fewer than $2e(F)/h\le e(F)/8$ edges.
Indeed, the edges of $F$ incident with any set of
at most $\lfloor n/2\rfloor-1$ vertices in $X$
form an avoiding edge set.
There are fewer
than $\lfloor n/2\rfloor-1$ vertices in $X$ of degree
greater than $4e(F)/(hn)$, as otherwise these vertices
would be incident with at least $e(F)/h$ edges
forming an avoiding edge set.
Hence the edges incident with all such vertices in $X$
form an avoiding edge set of size less than $e(F)/h$.
The same holds for $Y$, so deleting all such vertices
from both parts removes fewer than $2e(F)/h$ edges.

Consequently, the initial vertex deletion removes at most
$e(F)/4$ edges, giving $e(H)\ge3e(F)/8$.
The subsequent deletion of vertices $y\in Y$ with
$d_H(y)<d_F(y)/8$ removes at most $e(F)/8$ edges.
Hence $e(H_0)\ge e(F)/4$.
By (2), we have
$e(F)/4\le e(H_0)\le4e(F)|Y_0|/(hn)$,
yielding $|Y_0|\ge nh/16$.
\end{proof}

\smallskip\noindent\textbf{2. Sampling the first part.}
We aim to find a small subset of $X_0$ in which many
vertices of $Y_0$ have enough neighbours.
Let
$s=\lfloor q\log h/(100\log\log h)\rfloor$,
which serves as an upper bound on the sample size.
Note that $s=\Theta(n\log h/\log\log h)$ and,
since $n\ge\log h$, we have $s\ge2\log h$.

We choose each $x\in X_0$ independently with probability
$p_x=sd_F(x)/(2e(F))$, and let $X_1$ be the set of
chosen vertices.
By Claim~\ref{H0}(2), we have $p_x<1$.
For each $y\in Y_0$, let $t_y=\lceil4d_F(y)/h\rceil$
and let $Y_1=\{y\in Y_0:|N_{H_0}(y)\cap X_1|\ge t_y\}$.
The choice of $t_y$ ensures the degree bound in
Claim~\ref{H2}(1).
Sampling proportional to vertex degrees makes it easier
for vertices of larger degree to meet the larger threshold $t_y$.

\begin{claim}\label{X1Y1}
There is a choice of $X_1$ such that $|X_1|\le s$
and $|Y_1|\ge nh^{3/4}$.
\end{claim}
\begin{proof}
We first show that $\Pr(y\in Y_1)\ge h^{-1/8}$
for every $y\in Y_0$.
Fix $y\in Y_0$. We partition $N_{H_0}(y)$ into $t_y$ groups of sizes
differing by at most one, each of size $\Omega(h)$
by Claim~\ref{H0}(1).
Note that $y\in Y_1$ whenever $X_1$ meets every group.

Since $p_x\ge sd_F(y)/(2e(F))$ for every
$x\in N_{H_0}(y)$, for each group $U$ we have
\[
\Pr(U\cap X_1\ne\varnothing)
\ge1-\exp\left(-\Omega\left(\frac{shd_F(y)}{e(F)}\right)\right)
\ge\exp\left(-O\left(\frac{e(F)}{shd_F(y)}\right)\right).
\]
By independence across the groups and
$t_y=O(d_F(y)/h)$, we obtain
\[
\Pr(y\in Y_1)
\ge\prod_U\Pr(U\cap X_1\ne\varnothing)
\ge\exp\left(-O\left(\frac{e(F)}{sh^2}\right)\right)
\ge\exp(-O(\alpha\log h))
\ge h^{-1/8},
\]
where the third inequality follows from the choice of $s$
and the bound on $e(F)$.

Since $\mathbb E|X_1|\le s/2$, Chernoff's bound gives
$\Pr(|X_1|>s)\le e^{-s/6}\le h^{-1/3}$.
Therefore, by Claim~\ref{H0}(3),
\[
\mathbb E[|Y_1|\mathbf{1}_{\{|X_1|\le s\}}]
\ge |Y_0|(h^{-1/8}-h^{-1/3})
\ge nh^{3/4}.
\]
Hence there is a choice of $X_1$ such that
$|X_1|\le s$ and $|Y_1|\ge nh^{3/4}$.
\end{proof}

\smallskip\noindent\textbf{3. The neighbourhood property.}
Fix a choice of $X_1$ and $Y_1$ as in Claim~\ref{X1Y1}.

\begin{claim}\label{H2}
There is a subgraph $H_2=H_0[X_2\cup Y_2]$, where
$X_2\subseteq X_1$ and $Y_2\subseteq Y_1$, satisfying
the following.
(1) $|X_2|\le s$, $|Y_2|\ge nh^{1/2}$, and
$d_{H_2}(y)>2d_F(y)/h$ for every $y\in Y_2$.
(2) For every $A\subseteq X_2$ of size $q$,
fewer than $|Y_2|/(\log h)^6$ vertices of $Y_2$
have no neighbours in $A$ in $H_2$.
\end{claim}
\begin{proof}
Initially, let $X_2=X_1$ and $Y_2=Y_1$, and write
$H_2=H_0[X_2\cup Y_2]$ throughout the following process.
Whenever (2) fails for some set $A$, we retain only
those vertices of $Y_2$ having no neighbours in $A$
in $H_2$, and delete $A$ from $X_2$.
In this way, each retained vertex of $Y_2$ keeps all
its neighbours, while at least a $(\log h)^{-6}$
fraction of $Y_2$ is retained.

Since each step deletes $q$ vertices from $X_2$,
the process stops after at most $s/q$ steps,
at which point (2) holds.
Moreover, $|X_2|\le s$ and, for every $y\in Y_2$,
$d_{H_2}(y)=|N_{H_0}(y)\cap X_1|\ge t_y>2d_F(y)/h$.
By the choice of $s$, we also have
$
|Y_2|\ge |Y_1|(\log h)^{-6s/q}
\ge nh^{1/2},
$
which establishes (1).
\end{proof}

\smallskip\noindent\textbf{4. Finding a large avoiding edge set.}
We sample a subset $B$ of $Y_2$ so that
$E(H_2[X_2\cup B])$ is avoiding and satisfies
the condition in Claim~\ref{E_0}.

Let $b=\lceil n(\log h)^4\rceil$ and note that $b<|Y_2|$.
Let $B$ be a uniformly random subset of $Y_2$ of size $b$.
The choice of $b$ ensures that the final avoiding edge set
is sufficiently large, while keeping $B$ small enough
for the union bound below.

\begin{claim}\label{B}
There is a choice of $B$ such that for any
$A\subseteq X_2$ and $B'\subseteq B$ of size $q$,
there is an edge between $A$ and $B'$ in $H_2$.
\end{claim}
\begin{proof}
By Claim~\ref{H2}(2), for any $A\subseteq X_2$ of size $q$,
the probability that $B$ contains at least $q$ vertices
with no neighbours in $A$ in $H_2$ is at most
$\binom{b}{q}(\log h)^{-6q}$.
By a union bound, the probability that there exist sets
$A\subseteq X_2$ and $B'\subseteq B$ of size $q$
with no edges between them in $H_2$ is at most
\[
\binom{s}{q}\binom{b}{q}(\log h)^{-6q}
\le
\left(\frac{e^2sb}{q^2(\log h)^6}\right)^q
=\left(O(1/\log h)\right)^q<1,
\]
completing the proof.
\end{proof}

Fix a choice of $B$ as in Claim~\ref{B}
and let $E_0=E(H_2[X_2\cup B])$.
We claim that $E_0$ is avoiding.
Indeed, suppose that there is a copy of $P_n$ induced
in $G$ with all its edges in $E_0$.
Then it contains at least $3q$ vertices in each of
$X_2$ and $B$.
Choose $q$ vertices of the path in $X_2$.
Since these vertices have at most $2q$ neighbours
among the vertices of the path in $B$, we can find
$q$ vertices of the path in $B$ with no edges to
the chosen vertices in $G$, contradicting Claim~\ref{B}.

By Claim~\ref{H0}(2) and the choice of $b$, we have
\[
\sum_{x\in X_2}d_F(x)
\le\frac{4e(F)s}{hn}
=O(nh(\log h)^3)
\le\frac{bh}{16}
\le\sum_{y\in B}d_F(y).
\]
By Claim~\ref{H2}(1), $E_0$ is nonempty.
Combining this claim with the above inequality, we obtain
\[
h|E_0|
>2\sum_{y\in B}d_F(y)
\ge\sum_{v\in X_2\cup B}d_F(v)
\ge e(F)-e(F-V(E_0)),
\]
completing the proof.
\end{proof}

\begin{proof}[Proof of the lower bound of Theorem~\ref{thm:main}]
Let $\alpha$ and $h_0$ be as in Lemma~\ref{lem:extraction}
and choose a real $c>0$ and a positive integer $k_0$ such that
$0<c\ll1/k_0\ll\min\{\alpha,1/h_0\}$.
We prove by induction on $k\ge3$ that, whenever
$n\ge\log k$, every edge set $E\subseteq E(G)$
with $|E|\le cnf(k)$ can be coloured with at most $k$
colours so that each colour class is avoiding.
For $k<k_0$, we have $|E|\le cnf(k)<n-1$,
so one colour suffices.
Thus, we may assume that $k\ge k_0$ and $E$ is nonempty.

Let $h=\lfloor k/8\rfloor$ and choose a bipartite
subgraph $F$ with $E(F)\subseteq E$ and $e(F)\ge |E|/2$.
Since $f(k)=O(f(h))$, by the choice of $c$,
we have $e(F)\le cnf(k)\le\alpha nf(h)$.
Moreover, $h\ge h_0$ and $n\ge\log h$.
By Lemma~\ref{lem:extraction}, there is an avoiding
edge set of size at least $|E|/(2h)\ge4|E|/k$.
Colour these edges with a new colour.

Since $f(k-1)/f(k)=1-(2+o(1))/k\ge1-4/k$,
the number of uncoloured edges is at most
$(1-4/k)cnf(k)\le cnf(k-1)$.
As $n\ge\log(k-1)$, the induction hypothesis
yields a colouring of the remaining edges with at most
$k-1$ colours in which every colour class is avoiding
in the same host $G$, completing the proof.
\end{proof}

\section{The upper bound}\label{sec:upper}

Let $k$ and $n$ be integers with $n$ even and
$0<1/n\ll1/k\ll1$.
We will construct a bipartite graph $Q$ with
$O(nk^2(\log k)^2/\log\log k)$ edges.
Given any $k$-edge-colouring of $Q$, let $F$ be the spanning
subgraph formed by a largest colour class.
Our choice of $Q$ ensures that
$e(F)\ge e(Q)/k>10^4(\log k)|V(Q)|$.
The main idea is to use this high density to grow an induced
path in $F$ and then close it into a cycle of length $n$.
To this end, we start with a density bound for small vertex
sets and gradually increase both the set size and the
density bound until the bound first fails.
This gives us a dense set $S$ and a density bound for
smaller sets, which allows us to control the loss of edges
when growing an induced path in $F[S]$.
Our proof proceeds in four steps.

\medskip
\noindent\textbf{Step 1: The host graph.}
Put
$D=\lceil10^8k\log k\rceil$,
$N=\lceil10^{12}nD/\log\log k\rceil$ and $p=D/N$.
Thus $np\le10^{-12}\log\log k$.
Using a random construction, we obtain a bipartite graph
$Q$ on at most $2N$ vertices with $ND/2\le e(Q)\le ND$,
maximum degree at most $D$ and large girth.
We also control the number of edges between any two
vertex sets. In particular, putting $M_0=10^3(\log k)/p$,
we obtain $e(F[X])\le2000(\log k)|X|$ whenever $|X|\le M_0$.
This gives the initial density bound, while the large girth
and the edge distribution of $Q$ will help us control
chords and edge losses during the path construction.

\medskip
\noindent\textbf{Step 2: Extending and closing an induced path.}
We grow a path $P$ in $F$ in rounds, keeping it induced in $Q$.
At the beginning of each round, we have two vertex sets
$V\subseteq W$, where the endpoints of $P$ lie in $W$
and $V$ is the set remaining after the previous round
of deletions (initially, $V=W$).
In each round, we extend $P$ at both ends by
$h=\lceil(\log N)^2\rceil$ edges using random walks,
which first reach $V$ through $F[W]$ and then remain
entirely in $F[V]$.

To ensure that the path remains induced in $Q$ in subsequent
rounds, we delete from $V$ the vertices of the two walks
together with their neighbours in $Q$.
To ensure that the walks mix quickly, we further delete
vertices of small degree and partition the remaining
vertices into parts with few edges of $F$ between
different parts.
For each resulting part $U\subseteq V$, we continue
to extend the same path in the next round, using
$(U,V)$ in place of $(V,W)$.

If the process continues for sufficiently many rounds,
we obtain a path of length between $n-4h$ and $n-2h$.
We can then close it into a cycle of length $n$ by using
the remaining graph to join its two endpoints by a random
walk of the required length between $2h$ and $4h$.
The mixing property and the large girth of $Q$ allow us
to ensure that this cycle is induced in $Q$.
Thus, the main task is to control the loss of edges
so that the path can be extended for sufficiently many rounds.

\medskip
\noindent\textbf{Step 3: Comparing vertex weights.}
To control edge losses, we use a weighted edge count
as a technical tool, assigning weights to vertices
and edges and updating them after each round.
By increasing the weights of surviving vertices,
we compensate for much of the edge loss caused by
the vertex deletions in Step~2.

The difficulty is that our density bounds apply to ordinary
vertex sets rather than weighted ones.
Using the large girth of $Q$ and concentration estimates,
we compare weighted vertex sets arising during the process
with ordinary subsets of the starting vertex set.
This allows us to use density bounds on the original graph
to control the weighted edge losses.
 
\medskip
\noindent\textbf{Step 4: Putting everything together.}
Starting with the density bound from Step~1, we gradually
increase both $M$ and $U$ in the bound $e(F[X])\le U|X|$
for $|X|\le M$, until $M=2N$, while keeping
$U\le4000\log k$.
Since $e(F)>10^4(\log k)|V(Q)|$, the density bound must fail.
Considering the first failure, we obtain $M$ and $U$
such that $e(F[X])\le U|X|$ whenever $|X|\le M$, but
some larger set $S$ has more than $U|S|$ edges.

We now apply the path construction from Step~2 within $F[S]$.
The idea is to preserve the initial surplus of
$e(F[S])-U|S|$ edges during the process.
Since small parts contain at most $U$ edges per vertex,
removing them should not consume much of this surplus.
Using the weights and comparison from Step~3, we show
that a weighted version of this surplus is still positive
in expectation at the end of the process.
Consequently, at least one part remains after sufficiently
many rounds with positive probability.
\medskip

We use the following notation throughout the upper bound proof.
Put $\eps=(\log k)^{-1/20}$ to bound errors in the edge counts.
Throughout the proof, $O_k(\cdot)$, $o_k(\cdot)$ and
$\Omega_k(\cdot)$ refer to $N\to\infty$ with $k$ fixed;
an unsubscripted $o(1)$ refers to $k\to\infty$,
and all other implicit constants are absolute.

For a graph $F$ and vertex sets $X,Y\subseteq V(F)$,
write $e_F(X)=e(F[X])$ and let $e_F(X,Y)$ count the
edges between $X$ and $Y$, counting edges in $X\cap Y$ twice.
Write $d_F(v,X)=|N_F(v)\cap X|$ and
$N_F[v]=N_F(v)\cup\{v\}$.
For a vector $x$ indexed by vertices, put
$x(X)=\sum_{v\in X}x(v)$.
We use the usual inner product and norms
$\|x\|_1,\|x\|_2,\|x\|_\infty$.
Let $A_F$ be the adjacency matrix of $F$, $I$ the identity
matrix, $\one_X$ the indicator vector of $X$ and $\one$
the all-ones vector.
\subsection{The host graph}

We need bounded degrees and few edges between vertex sets;
large girth will rule out short chords during path extensions.
We allow vertex weights in the edge bound so that it also applies
to degrees and walk probabilities.

\begin{lemma}\label{lem:host}
There exists a bipartite graph $Q$ on at most $2N$ vertices
with $ND/2\le e(Q)\le ND$, $\Delta(Q)\le D$ and
$\operatorname{girth}(Q)>2\lceil\sqrt{\log N}\rceil+2$.
For any nonnegative vectors $x,y\in\mathbb R^{V(Q)}$,
\begin{equation}\label{eq:host-cut}
x^\top(I+A_Q)y
\le2p\|x\|_1\|y\|_1+
5(\log k)\bigl(\|x\|_1\|y\|_\infty+\|x\|_\infty\|y\|_1\bigr).
\end{equation}
\end{lemma}

For $x=\one_X$ and $y=\one_Y$, the left-hand side is
$e_Q(X,Y)+|X\cap Y|$. The identity matrix accounts for the vertex
itself in a closed neighbourhood.

\begin{proof}
\stepcounter{claimproof}
Put $a=\lceil\sqrt{\log N}\rceil$. Let $G$ be the union of $D$ independent uniformly random perfect
matchings between two parts $L,R$ of size $N$, allowing parallel edges.
Then $e(G)=ND$ and every vertex has degree $D$, counting multiplicity.

\begin{claim}\label{cl:host-cuts}
With probability at least $3/4$,
$e_G(X,Y)\le2p|X||Y|+4(|X|+|Y|)\log k$
for all $X\subseteq L$ and $Y\subseteq R$.
\end{claim}
\begin{proof}
Fix nonempty $X,Y$ and put $t=|X|+|Y|$, $Z=e_G(X,Y)$ and
$\mu=\mathbb EZ=p|X||Y|\le pt^2/4$.
In one matching, the edge count is the number of vertices in $Y$
among $|X|$ uniformly sampled vertices of $R$, chosen without replacement.
Hoeffding's comparison with sampling with replacement
\cite[Theorem~4]{Hoeffding} and independence of the matchings give
$\mathbb E b^Z\le(1+(b-1)|Y|/N)^{D|X|}\le e^{(b-1)\mu}$
for every $b>1$.
Take $b=e+2N/(k^2t)$.
Since $D\le2k^2$, $(b-1)\mu\le2\mu+t$.
As $b\ge e$, Markov's inequality gives
$\Pr(Z>2\mu+4t\log k)\le e^tb^{-4t\log k}$.
There are at most $\binom{2N}{t}\le(2eN/t)^t\le(ek^2b)^t$
choices of $(X,Y)$.
The probability of a violation among these pairs is therefore at most
$(e^2k^2b^{1-4\log k})^t\le(e^3/k^2)^t$.
Summing over $t\ge2$ proves the claim.
\end{proof}

\begin{claim}\label{cl:host-cycles}
The expected number of cycles of length at most $2a+2$ in $G$,
counting parallel pairs as cycles of length two, is $N^{o_k(1)}$.
\end{claim}
\begin{proof}
There are at most $(2N)^iD^i$ choices of an $i$-cycle
with each edge assigned to a matching.
The assigned edges occur with probability at most $(2/N)^i$:
$j$ prescribed disjoint edges lie in one uniform perfect matching
with probability $1/(N(N-1)\cdots(N-j+1))\le(2/N)^j$,
and incompatible edges have probability zero.
Thus the expectation is at most
$\sum_{i=2}^{2a+2}(4D)^i=N^{o_k(1)}$.
\end{proof}

By Markov's inequality, with probability $1-o_k(1)$
there are fewer than $ND/2$ short cycles.
Choose an outcome also satisfying Claim~\ref{cl:host-cuts}
and delete one edge from each remaining cycle of length at most $2a+2$.
The resulting simple graph $Q$ has the required edge count,
maximum degree and girth.

For $X,Y\subseteq V(Q)$, apply Claim~\ref{cl:host-cuts}
to $(X\cap L,Y\cap R)$ and $(Y\cap L,X\cap R)$.
Adding the bounds and then $|X\cap Y|$ proves
\eqref{eq:host-cut} for indicator vectors.
For nonzero nonnegative $x,y$, choose random subsets $X,Y$
independently, including $v$ in $X$ with probability
$x(v)/\|x\|_\infty$ and in $Y$ with probability
$y(v)/\|y\|_\infty$.
Independence gives
$x^\top(I+A_Q)y=\|x\|_\infty\|y\|_\infty
\mathbb E[e_Q(X,Y)+|X\cap Y|]$.
Applying the indicator bound and using
$\mathbb E|X|=\|x\|_1/\|x\|_\infty$ and
$\mathbb E|Y|=\|y\|_1/\|y\|_\infty$ gives~\eqref{eq:host-cut}.
If either vector is zero, the bound is immediate.
\end{proof}

\subsection{Extending and closing the path}\label{sec:search}

Fix $Q$ from Lemma~\ref{lem:host} and a spanning subgraph $F$ of $Q$.
We extend a path in $F$ at both ends by random walks,
keeping it induced in $Q$.
After each extension, we delete the closed $Q$-neighbourhoods
of the added vertices to prevent later chords.
Since the new endpoints are deleted, the next walks first run
in the graph before deletion and then enter a remaining subgraph.
We may also delete vertices or split the remaining sets to keep
minimum degree at least three and avoid sparse cuts.

We use the following mixing estimate to enter a smaller remaining
subgraph and to close a path at the required length.

In a graph $W$ of minimum degree at least two, a non-backtracking walk
moves from a directed edge $(u,v)$ to a uniformly chosen edge $(v,w)$
with $w\ne u$. Let $P_W$ be its transition matrix, indexed by the directed
edges of $W$. Thus $P_W^t(e,f)$ is the probability of reaching $f$
after $t$ transitions from $e$.
Each row and column sums to one, and
$P_W(e,f)=P_W(\overline f,\overline e)$, where $\overline e$ is the
reverse of $e$. In a bipartite graph, partition the directed edges by
the part containing their initial vertex. A walk alternates between these
two classes. Call directed edges $e,f$ and an integer $t\ge0$
\emph{compatible}
if the initial vertices of $e,f$ lie in the same part when $t$ is even
and in different parts when $t$ is odd.

\begin{lemma}[{\cite{Anantharaman}}]\label{lem:nbmix}
Let $D_1,\lambda>0$ and let $W$ be a bipartite graph with
$|V(W)|\le2N$ and $3\le\delta(W)\le\Delta(W)\le D_1$.
Let $P=P_W$.
Suppose $e_W(X,V(W)\setminus X)\ge\lambda|X|$ whenever
$X\subseteq V(W)$ and $|X|\le|V(W)|/2$.
There exists $C=C(D_1,\lambda)>0$ such that, for all compatible
$e,f,t$ with $t\ge C\log N$,
$|P^t(e,f)-1/e(W)|\le1/(N^3e(W))$.
\end{lemma}

Anantharaman~\cite{Anantharaman} states her result for non-bipartite
graphs. Her proof also gives mixing within each class of directed edges
with the required parity. We include a proof in Appendix~\ref{app:nbmix}.

We apply Lemma~\ref{lem:nbmix} with $D_1=D$ and $\lambda=1/k^2$
in large subgraphs of $F$.
Call $F[V]$ a \emph{walk graph} if $|V|\ge N/k^2$,
$\delta(F[V])\ge3$, and
$e_F(X,V\setminus X)\ge|X|/k^2$ for every
$X\subseteq V$ with $|X|\le|V|/2$.
For $v\in V$, put $\mu_V(v)=d_{F[V]}(v)/(2e_F(V))$,
and put $\mu_V(v)=0$ outside $V$.
Thus $\mu_V$ gives each vertex its proportion of the total degree
of $F[V]$.
Write $x_+=\max\{x,0\}$, also applied coordinatewise to vectors.

Starting with one edge in any walk graph $F[V]$, we aim
to perform the following random procedure.
In each round, we extend the current path by
$h=\lceil(\log N)^2\rceil$ edges at each end, keeping it
induced in $Q$.
This length is much larger than the mixing time
$O_k(\log N)$ but much smaller than $n$.
We then delete $O_k(h)$ vertices from $V$, including
all vertices in the closed $Q$-neighbourhoods of the
two extensions, with their starting vertices included.
We may further delete vertices and partition the remaining
vertices into disjoint sets inducing walk graphs, and
continue separately in each set with the same extended path.

Put $J=\lfloor(n-1)/(2h)\rfloor$.
At stage $j$, $j$ rounds have been completed, so the path
has $1+2jh$ edges.
At stage $J-1$, between $2h$ and $4h$ further edges remain
to form a cycle of length $n$.

To control vertex deletions, put $r=10^5ph$.
To control edge losses, we will use the following condition
on the current walk graph $F[V]$:
\begin{equation}\label{eq:excess}
\sum_{v\in V}\mu_V(v)\bigl(\mu_V(N_Q[v])-10^4p\bigr)_+
\le p\eps^4.
\end{equation}

\begin{lemma}\label{lem:walk}
With the notation above, the random procedure described
above can be carried out so that the following hold.
\begin{enumerate}[(i)]
\item If any branch reaches stage $J-1$ with a walk graph,
then $F$ contains a $C_n$ induced in $Q$.
\item Conditional on the history before each round, every
vertex of $V$ is deleted with probability at least $r$.
\item If \eqref{eq:excess} holds, the conditional expected
edge loss in $F[V]$ during the round, before any further
removals or splits, is at most
$(2r+20ph\eps^4)e_F(V)+O_k(\log N)$.
\end{enumerate}
\end{lemma}

We use~\eqref{eq:excess} to bound the expected edge loss from vertices
whose closed host neighbourhoods have unusually large total degree
in $F[V]$. We verify it for the remaining sets in the density proof.
\begin{proof}[Proof of Lemma~\ref{lem:walk}]
\stepcounter{claimproof}
We first show how to carry out each round of the procedure,
establishing (ii) and (iii). We then prove (i) by showing
how to close the path after $J-1$ rounds.

By Lemma~\ref{lem:nbmix}, choose $\ell=\lceil C_k\log N\rceil$
so that, in every walk graph $F[V]$, all compatible $e,f,t$
with $t\ge\ell$ satisfy
\begin{equation}\label{eq:walk-mixing}
P_{F[V]}^t(e,f)\ge\frac1{2e_F(V)}.
\end{equation}
Recall $a=\lceil\sqrt{\log N}\rceil$. Thus $a<\ell<h$ and
$h^22^{-a}=o_k(h^{-2})$.

\smallskip\noindent\textbf{1. Avoiding repeated vertices and chords.}
A \emph{contact} occurs when the vertices at two nonconsecutive positions
of a proposed path or cycle coincide or are adjacent in $Q$.

Consider a non-backtracking walk through fixed walk graphs, switching
at prescribed times and stopping if its current directed edge does not
belong to the next graph.

\begin{claim}\label{cl:walk-contact}
For every $v\in V(Q)$ and integer $t\ge a$, such a walk completes
$t$ transitions and ends in $N_Q[v]$ with probability at most
$(D+1)2^{-a}$.
\end{claim}
\begin{proof}
Condition on the first $t-a$ transitions. By the girth bound, from the
current directed edge there is at most one non-backtracking walk of
$a$ transitions ending at any given vertex. Each transition has
probability at most $1/2$, including after a change of graph.
Summing over the at most $D+1$ vertices of $N_Q[v]$ proves the claim.
\end{proof}

Claim~\ref{cl:walk-contact} bounds contacts within one walk at positions
separated by at least $a$ transitions; the girth bound excludes
shorter contacts. It also bounds contacts between independent walks
when at least one position occurs after $a$ transitions: fix the other
walk first. Walks of length $O(h)$ have $O(h^2)$ such pairs,
with total contact probability $O_k(h^22^{-a})=o_k(h^{-2})$.

Contacts involving only the old path and the first $a$ steps of the
two extensions need a separate bound.
For a path $P$ in $F$ induced in $Q$, orient each end edge towards its endpoint.
An extension of length $t$ takes $t$ transitions from a directed
end edge and adds $t$ edges to $P$.
Call $P$ \emph{safe} in a walk graph $F[W]$ if its two directed end edges belong to
$F[W]$ and two independent extensions of length $\ell$ in $F[W]$
give an induced path in $Q$ with probability at least $1-1/h$.
A single edge is safe in any walk graph containing it, using its two
orientations as the directed end edges. A contact involving only
the first $a$ transitions would give a cycle of length
at most $2a+2$; Claim~\ref{cl:walk-contact} and a union bound control
all remaining contacts.

\smallskip\noindent\textbf{2. Extending the path.}
At the start of a round, let $P$ be safe in $F[W]$ and let $F[V]$
be the current walk graph, with $V\subseteq W$.
The set $W$ is kept from before the preceding deletions.
Except in the first round, $V$ avoids the closed $Q$-neighbourhoods
of all vertices of $P$. Initially, take $W=V$ and let $P$ be any edge
of $F[V]$.

The first $\ell$ transitions bring each extension into $F[V]$.
From each directed end edge $e$ of $P$, choose $f$ uniformly
from the directed edges of $F[V]$ compatible with $e,\ell$,
then sample an $\ell$-transition walk in $F[W]$ conditional on ending
at $f$. These entrance walks have uniform last edges in the required
classes in $F[V]$.
By~\eqref{eq:walk-mixing}, the probability of an entrance walk,
including the uniform choice of $f$, is at most
$1/(e_F(V)P_{F[W]}^\ell(e,f))\le2e_F(W)/e_F(V)=O_k(1)$ times
its probability under the unconditioned non-backtracking walk in $F[W]$,
whose last edge is not prescribed. Here $e_F(V)\ge3N/(2k^2)$ and
$e_F(W)\le DN$.
Choose the two walks independently and continue them independently in $F[V]$
to time $h+\ell$. The first $h$ transitions at each end give the
proposed path; the extra $\ell$ transitions help bound the probability
that this proposal is not safe.

\begin{claim}\label{cl:safe-extension}
The proposed path is induced in $Q$ and safe in $F[V]$ with probability
$1-O_k(1/h)$.
\end{claim}
\begin{proof}
Contacts involving only $P$ and the first $\ell$ transitions have
probability $O_k(1/h)$, since $P$ is safe and each walk probability
changes by a factor $O_k(1)$.
After time $\ell$, all new vertices lie in $V$ and cannot meet
or have neighbours on $P$, except in the first round, when $P$ is a
single edge. Claim~\ref{cl:walk-contact} and a union bound
give probability $o_k(h^{-2})$ for all other contacts, including those
with this initial edge.
Thus the proposal is induced with probability $1-O_k(1/h)$.

If the proposal is induced but not safe in $F[V]$, then, conditional
on the first $h$ transitions, the final $\ell$ transitions create a
contact with probability greater than $1/h$.
Such a contact involves a position after time $h$, so its unconditional
probability is $o_k(h^{-2})$ by Claim~\ref{cl:walk-contact}
and the same union bound.
The probability that the proposal is induced but not safe is therefore
$o_k(1/h)$, proving the claim.
\end{proof}

Sample the first $h$ transitions at both ends conditional on the
proposal being induced in $Q$ and safe in $F[V]$.

\smallskip\noindent\textbf{3. Controlling vertex and edge losses.}
To establish (ii) and (iii), we add deletions to ensure
that each vertex of $V$ is deleted with probability at
least $r$, while keeping the expected edge loss small.
Before conditioning on success, the directed edge at each time
$\ell,\ldots,h$ is uniform in its class in $F[V]$: this holds at time
$\ell$, and each column of the transition matrix sums to one.
Its last vertex is $u$ with probability at most
$2\mu_V(u)$.

First delete from $V$ the closed $Q$-neighbourhoods of the vertices
at times $\ell,\ldots,h$ of the two successful extensions.
Let $a_v$ be the deletion probability of $v\in V$.
By Claim~\ref{cl:safe-extension} and a union bound,
$a_v\le4h\mu_V(N_Q[v])/(1-O_k(1/h))\le10h\mu_V(N_Q[v])$.
Independently choose $\lceil r|V|\rceil$ vertices uniformly from $V$;
each vertex is chosen with probability $q\ge r$.
For each chosen vertex $v$ with $a_v<r$ that survives the deletions
defining $a_v$, delete it with probability $(r-a_v)/((1-a_v)q)$.
This number is at most one; the deletion probability is now
$\max\{r,a_v\}$ for each $v$.
If~\eqref{eq:excess} holds, then
\[
\sum_{v\in V}\mu_V(v)\max\{r,a_v\}
\le r+10h\sum_{v\in V}\mu_V(v)(\mu_V(N_Q[v])-10^4p)_+
\le r+10ph\eps^4.
\]
Every lost edge has a deleted endpoint, so summing the degrees of
deleted vertices bounds the expected edge loss by
$(2r+20ph\eps^4)e_F(V)$.
Also delete from $V$ the closed neighbourhoods of the vertices at times
$0,\ldots,\ell-1$ of both extensions. As $\Delta(Q)\le D=O_k(1)$,
these deletions lose $O_k(\log N)$ further edges.
In total, we delete $O_k(h)$ vertices, including the extra sample since
$r|V|=O_k(h)$.

Any remaining set $V'\subseteq V$ inducing a walk graph can be used
in the next round: the extended path is safe in $F[V]$, and $V'$
avoids the closed neighbourhoods of this path.
Thus we replace $(W,V)$ by $(V,V')$.

\smallskip\noindent\textbf{4. Closing the path.}
To prove (i), suppose that a walk graph remains at stage $J-1$.
The current path has length $1+2(J-1)h$, so we need
$t=n-1-2(J-1)h\in[2h,4h)$ further edges.
Choose two independent entrance walks with last edges $f,z$
uniform in the required classes in $F[V]$.
Join $f$ to $\overline z$ in $F[V]$ by a non-backtracking
walk of $t-2\ell+1$ transitions, conditional on its last edge being
$\overline z$.
The current path has odd length, so $f,\overline z$ start in the same
part. The required number of transitions is even and at least $\ell$,
making this choice possible by~\eqref{eq:walk-mixing}.
Following the first walk, this joining walk and the reversed second
walk adds $\ell+(t-2\ell+1)+(\ell-1)=t$ edges; the common edge
$\overline z$ is counted only once.

Fix only the first entrance walk. Since $\overline z$ remains uniform in the required
class, each joining walk has at most twice its probability under an
unconditioned walk from $f$, by~\eqref{eq:walk-mixing}.
Together with the earlier bound for the first entrance walk, the whole walk
from that end has at most $O_k(1)$ times its probability under an
unconditioned walk that switches from $F[W]$ to $F[V]$ after $\ell$ transitions.
Fixing only the second entrance and reading the joining walk backwards
gives the same comparison from the other end.
Every pair of new positions lies in the joining walk together with
one entrance, unless its positions lie in different entrances.
The girth bound excludes
short contacts within either walk, and Claim~\ref{cl:walk-contact}
bounds the others. Safety bounds contacts between the entrance walks
or with $P$ by $O_k(1/h)$. The joining walk lies in $V$ and
cannot meet or have neighbours on $P$. Thus the total contact probability
is $O_k(1/h)+o_k(h^{-2})<1$.
A choice with no contacts gives a $C_n$ in $F$ induced
in $Q$, completing the proof.
\end{proof}
\subsection{Comparing vertex weights}\label{sec:compare}

Give every vertex of a nonempty set $S_0\subseteq V(Q)$ weight one.
We increase the weights of surviving vertices to compensate for random
deletions. The next lemma compares the weighted sets with subsets of
$S_0$, allowing us to apply density bounds to weighted edge counts.

Before each random round, we may remove vertices deterministically
and split the remaining vertices into sets inducing walk graphs.
All choices use only the preceding outcomes.
Perform an independent round of Lemma~\ref{lem:walk} in each
remaining set, and stop after at most $J$ rounds.
Put $\rho_j=(1-r)^j$.
After $j$ rounds, give each remaining vertex weight $1/\rho_j$.
A randomly deleted vertex has weight zero from then on;
a deterministically removed vertex keeps its weight at removal,
so we can later compare sets removed at different stages.
Write $\omega_j$ for these weights and $\omega$ when the stage
is clear. Keep the weights fixed after stopping.

Since a remaining vertex survives a round with probability at most
$1-r$, its expected weight cannot increase.
Thus $\mathbb E\omega_j(v)\le1$.
Also $r=o_k(1)$ and $2Jh\le n$, so for every $j\le J$,
\begin{equation}\label{eq:survival-bound}
\log(1/\rho_j)\le2Jr\le10^5np\le10^{-7}\log\log k,
\qquad\text{and hence }\rho_j\ge\eps.
\end{equation}

We compare weights using a fixed vector $d$ with $d(v)\ge U\ge1$,
later taken to be the degrees before deletion.
For vectors on $S_0$, define
$\langle x,y\rangle_d=\sum_{v\in S_0}d(v)x(v)y(v)$
and $\|x\|_d=\sqrt{\langle x,x\rangle_d}$.
Let $T$ have rows and columns indexed by $S_0$ and satisfy
\begin{equation}\label{eq:matrix-conditions}
0\le T(v,u)\le1/U,\quad
T(v,u)=0\ \text{if }u\notin N_Q[v],\quad
\sum_uT(v,u)\le1,\quad
d(v)T(v,u)=d(u)T(u,v).
\end{equation}
Thus $(Tx)(v)$ only depends on $x(u)$ for $u\in N_Q[v]$.
The last identity gives
$\langle Tx,y\rangle_d=\langle x,Ty\rangle_d$.
Cauchy--Schwarz also gives
$\|Tx\|_d^2\le\sum_{v,u}d(v)T(v,u)x(u)^2
=\sum_u d(u)x(u)^2\sum_vT(u,v)\le\|x\|_d^2$.

\begin{lemma}\label{lem:comparison}
Before the procedure, fix $U\ge1$, a vector $d$ with $d(v)\ge U$,
at most two matrices $T$
satisfying~\eqref{eq:matrix-conditions}, and at most three real
vectors $f$ on $S_0$, where $d(v),|f(v)|=O_k(1)$.
With probability $1-o_k(1)$, at every stage and for every
$0\le z\le\omega$ coordinatewise, there is a set $X\subseteq S_0$
with indicator vector $x=\one_X$ such that, for all the fixed
$f$ and $T$,
\begin{equation}\label{eq:comparison}
\langle f,z-x\rangle=o_k(N)
\qquad\text{and}\qquad
\|T(z-x)\|_d\le4U^{-1/2}\|z-x\|_d+o_k(\sqrt N).
\end{equation}
\end{lemma}

The first estimate compares sizes and vertex costs;
the second compares edges and degrees in neighbourhoods.
We use the girth of $Q$ to show that each fixed matrix has few
eigenvalues of large absolute value.

For a subspace $\mathcal U\subseteq\mathbb R^{S_0}$, let
$P_{\mathcal U}$ be the orthogonal projection for the inner product
$\langle\cdot,\cdot\rangle_d$. Thus $P_{\mathcal U}x\in\mathcal U$
and $x-P_{\mathcal U}x$ is orthogonal to every vector in $\mathcal U$.

\begin{proof}[Proof of Lemma~\ref{lem:comparison}]
\stepcounter{claimproof}
Let $\mathcal U$ be spanned by the vectors $f/d$, where division is
coordinatewise, and by the eigenvectors of each fixed matrix $T$ with
eigenvalues of absolute value greater than $4/\sqrt U$.
Thus $\mathcal U$ is fixed before the procedure.
For each $0\le z\le\omega$, we will choose $X$ so that
$\|P_{\mathcal U}(z-\one_X)\|_d=o_k(\sqrt N)$.
On vectors orthogonal to $\mathcal U$, each $T$ has norm at most $4/\sqrt U$.

\smallskip\noindent\textbf{1. Bounding the dimension.}
\begin{claim}\label{cl:dimension}
$\dim\mathcal U=o_k(N/h^4)$.
\end{claim}
\begin{proof}
Fix $T$ and $v\in S_0$. Regard $T(v,u)$ as the probability of a move
from $v$ to $u$, stopping with the remaining probability.
A walk returning to $v$ after $2a$ steps stays within distance $a$
of $v$ in $Q$. These vertices induce a tree by the girth bound.
Every such walk has at least $a$ steps towards $v$ or at the same
vertex. Each such step has at most one possible next
vertex, chosen with probability at most $1/U$. The total probability
of moving away from $v$ is at most one.
There are at most $3^{2a}$ sequences of the three step types, giving
$T^{2a}(v,v)\le(9/U)^a$ and
$\tr(T^{2a})\le|S_0|(9/U)^a$.
The balance identity in~\eqref{eq:matrix-conditions} makes $T$
symmetric for the $d$-inner product, so its eigenvalues are real.
Thus at most $|S_0|(9/16)^a$ eigenvalues have absolute value greater
than $4/\sqrt U$, counted with multiplicity.
There are at most two matrices and three vectors $f/d$, so
$\dim\mathcal U\le3+2|S_0|(9/16)^a=o_k(N/h^4)$.
\end{proof}

\smallskip\noindent\textbf{2. Bounding weighted sums.}
We first bound one weighted sum, then use a union bound to control
all directions in $\mathcal U$.

\begin{claim}\label{cl:one-vector}
Fix a nonnegative vector $g$ with $\|g\|_d\le1$. Then
$\Pr(\langle\omega_j-\one,g\rangle_d>\sqrt N/h)
\le\exp(-\Omega_k(N/h^3))$ for every stage $j$.
\end{claim}
\begin{proof}
Condition on the history after the deterministic removals at stage $j$,
and write $\mathbb E_j$ for conditional expectation.
Let $B$ be the deleted set in the next random round and $q_v\ge r$
the deletion probability of a remaining vertex $v$.
We bound the deleted weight from below by
$Y=\sum_{v\in B}rd(v)g(v)/(q_v\rho_{j+1})$.
The factors $r/q_v\le1$ make its conditional mean equal to the
increase in $\langle\omega,g\rangle_d$ caused by changing the
remaining weights from $1/\rho_j$ to $1/\rho_{j+1}$.
Thus the net change $\Delta_j$ satisfies
$\Delta_j\le\mathbb E_jY-Y$.

There are at most $2k^2$ walk graphs, so $|B|=O_k(h)$ by
Lemma~\ref{lem:walk}. Using $d(v)=O_k(1)$, $\rho_{j+1}\ge\eps$
and $\|g\|_d\le1$, Cauchy--Schwarz gives
\[
\mathbb E_jY^2
\le O_k(h)\sum_{v\text{ remaining}}\frac{r^2}{q_v}d(v)g(v)^2
\le O_k(hr)=O_k(h^2/N).
\]
For $\theta\ge0$, the inequality $e^{-t}\le1-t+t^2/2$ gives
$\mathbb E_j e^{\theta\Delta_j}
\le e^{\theta\mathbb E_jY}\mathbb E_j e^{-\theta Y}
\le e^{\theta^2\mathbb E_jY^2/2}
\le e^{O_k(\theta^2h^2/N)}$.
Deterministic removals leave weights unchanged; after stopping,
set all further increments to zero.
Iterating over at most $J=O_k(N/h)$ rounds and applying Markov's
inequality with $\theta$ a sufficiently small positive multiple of
$\sqrt N/h^2$ proves the claim.
\end{proof}

\begin{claim}\label{cl:uniform-concentration}
With probability $1-o_k(1)$, at every stage we have
$\sup_{g\in\mathcal U,\ \|g\|_d\le1}
\langle\omega-\one,g_+\rangle_d=o_k(\sqrt N)$.
\end{claim}
\begin{proof}
Choose a finite set in the unit ball of $\mathcal U$ so that every vector
in that ball is within $1/h$ of a chosen vector in the $d$-norm.
The volume bound gives such a set of size at most
$(1+2h)^{\dim\mathcal U}$, whose logarithm is $o_k(N/h^3)$ by
Claim~\ref{cl:dimension}.
Apply Claim~\ref{cl:one-vector} to the positive part of each chosen
vector and take a union bound over these vectors and all stages.
With probability $1-o_k(1)$, every resulting sum is at most
$\sqrt N/h$.
Since $\|g_+-g'_+\|_d\le\|g-g'\|_d$ and
$\|\omega-\one\|_d=O_k(\sqrt N)$, replacing an arbitrary vector
by one within $1/h$ changes its sum by $O_k(\sqrt N/h)$.
\end{proof}

\smallskip\noindent\textbf{3. Choosing a vertex set.}
Work on the event in Claim~\ref{cl:uniform-concentration} and fix a
stage and a vector $0\le z\le\omega$.

\begin{claim}\label{cl:rounding}
There is a set $X\subseteq S_0$, with indicator vector $x$, such that
$\|P_{\mathcal U}(z-x)\|_d=o_k(\sqrt N)$.
\end{claim}
\begin{proof}
Choose $X\subseteq S_0$ whose indicator vector $x$ minimizes
$\|P_{\mathcal U}(z-x)\|_d^2$, and put
$g=P_{\mathcal U}(z-x)$.
For each vertex $v$, compare $x$ with the indicator obtained by
including $v$ if $g(v)>0$ and excluding it otherwise.
Writing $\delta=\one_{\{g(v)>0\}}-x(v)$, minimality gives
\[
0\le\|g-\delta P_{\mathcal U}\one_{\{v\}}\|_d^2-\|g\|_d^2
=-2\delta d(v)g(v)+\delta^2\|P_{\mathcal U}\one_{\{v\}}\|_d^2.
\]
Since $\delta g(v)=g_+(v)-x(v)g(v)$ and $|\delta|\le1$, summing
over $v$ gives
$2\langle\one,g_+\rangle_d-2\langle x,g\rangle_d
\le\sum_v\|P_{\mathcal U}\one_{\{v\}}\|_d^2=o_k(N)$.
The last bound follows from
$\sum_v\|P_{\mathcal U}\one_{\{v\}}\|_d^2
\le\|d\|_\infty\dim\mathcal U$ and Claim~\ref{cl:dimension},
using the orthonormal basis $\one_{\{v\}}/\sqrt{d(v)}$.
As $0\le z\le\omega$, we obtain
\[
\|g\|_d^2=\langle g,z-x\rangle_d
\le\langle g_+,\omega-\one\rangle_d+o_k(N)
\le o_k(\sqrt N)\|g\|_d+o_k(N),
\]
where the last inequality uses Claim~\ref{cl:uniform-concentration}.
Thus $\|g\|_d=o_k(\sqrt N)$.
\end{proof}

Let $x$ be given by the claim and put $g=P_{\mathcal U}(z-x)$.
Since $f/d\in\mathcal U$ and $\|f/d\|_d=O_k(\sqrt N)$,
Cauchy--Schwarz gives
$|\langle f,z-x\rangle|=|\langle f/d,g\rangle_d|=o_k(N)$.
Also, $z-x-g$ is orthogonal to every eigenspace of $T$ with eigenvalue
of absolute value greater than $4/\sqrt U$. Its image under $T$
therefore has norm at most $4\|z-x-g\|_d/\sqrt U$.
Using $\|Tg\|_d\le\|g\|_d$ and
$\|z-x-g\|_d\le\|z-x\|_d$, we obtain
$\|T(z-x)\|_d\le4U^{-1/2}\|z-x\|_d+o_k(\sqrt N)$.
This proves Lemma~\ref{lem:comparison}.
\end{proof}

\subsection{Finding an induced cycle in a dense set}\label{sec:density}

We now combine the path construction and the comparison lemma
to find an induced cycle in a dense subgraph $F$ of $Q$.
The host bound already gives $e_F(X)\le2000(\log k)|X|$ for small
sets $X$. The next lemma allows us to construct the cycle
when such a density bound holds for small sets but fails,
even with a slightly larger coefficient, for a larger set.

Put $M_0=1000\log k/p$.
For $M_0\le M<2N$, let
\begin{equation}\label{eq:scale}
M'=\min\{2N,M\max\{2,pM/(\log k)^2\}\},
\qquad \eta=\eps+\frac{\log k}{pM}.
\end{equation}
This choice lets us increase the allowed set size from $M_0$
to $2N$ in $O(\log\log k)$ steps.

\begin{lemma}\label{lem:growth}
Let $F$ be a spanning subgraph of $Q$, and let
$2000\log k\le U\le4000\log k$ and $M_0\le M<2N$.
Suppose that $e_F(X)\le U|X|$ for every $X\subseteq V(Q)$
with $|X|\le M$, but that $e_F(S)>(1+20\eta)U|S|$
for some $S\subseteq V(Q)$ with $|S|\le M'$.
Then $F[S]$ contains a copy of $C_n$ induced in $Q$.
\end{lemma}

\begin{proof}
\stepcounter{claimproof}
By passing to a smallest subset of $S$ violating the bound
$e_F(S)\le(1+20\eta)U|S|$, we may assume that every proper
subset satisfies the bound. Put $s=|S|$.
By the density bound for small sets, $M<s\le M'$.
By minimality, $d(v):=d_{F[S]}(v)>(1+20\eta)U$ for every $v\in S$.
Deleting one vertex also gives
$e_F(S)\le(1+20\eta)U(s-1)+D\le2Us$,
since $\eta\le1/100$ and $s=\Omega_k(N)$.
All degrees $d(v)$ refer to this fixed graph $F[S]$.

\smallskip\noindent\textbf{1. Preparing the vertex set.}
Remove a small set $A$ to obtain degree bounds for
verifying~\eqref{eq:excess}.
When $s>2M$, a maximum-degree bound will suffice;
when $s\le2M$, we also bound the sum of degrees
in each closed neighbourhood in $Q$.
If $s>2M$, put
$A=\{v\in S:d(v)>8Us/(\eps^2M)\}$.
If $s\le2M$, we cap the degrees before applying the weighted cut bound:
put $f(v)=\min\{d(v),100ps\}$ and
$A=\{v\in S:f(N_Q[v]\cap S)>100pUs\}$.
Let $S_0=S\setminus A$.

\begin{claim}\label{cl:prepared-set}
$|A|\le\eta M/4$.
If $s>2M$, then $d(v)\le8Us/(\eps^2M)$ for every $v\in S_0$.
If $s\le2M$, then $|A|\le\log k/(4p)$, $d(v)\le100ps$ and
$\sum_{u\in N_Q[v]\cap S_0}d(u)\le100pUs$ for every $v\in S_0$.
\end{claim}
\begin{proof}
If $s>2M$, the bound on $d(v)$ follows from the definition of $A$,
and $\sum_{v\in S}d(v)=2e_F(S)\le4Us$ gives
$|A|\le\eps^2M/2\le\eta M/4$.

Suppose $s\le2M$. Since $\|f\|_1\le4Us$ and
$\|f\|_\infty\le100ps$, applying~\eqref{eq:host-cut} to $\one_A,f$ gives
$100pUs|A|\le(8pUs+500ps\log k)|A|+20Us\log k$.
As $U\ge2000\log k$, we obtain $|A|\le\log k/(4p)\le\eta M/4$.
Also $f(u)\ge U$ for every $u\in S$.
Thus $|N_Q[v]\cap S|\le100ps$ for $v\in S_0$,
which implies $d(v)=f(v)\le100ps$.
The definition of $A$ gives
$\sum_{u\in N_Q[v]\cap S_0}d(u)\le f(N_Q[v]\cap S)\le100pUs$.
\end{proof}

For $v\in S_0$, put $b(v)=d_F(v,A)$.
To account for these deleted edges, use the vertex cost
$c(v)=\max\{\eps U,U-b(v)\}$ in place of $U$.
The lower bound $c(v)\ge\eps U$ will ensure minimum degree at least three.
The next claim bounds $e_F(S_0)-c(S_0)$ from below and
$e_F(X)-c(X)$ from above for the small sets removed later.

\begin{claim}\label{cl:vertex-costs}
We have
\begin{align}
e_F(S_0)-c(S_0)&\ge e_F(S)-(1+2\eta)Us,\label{eq:initial-surplus}\\
e_F(X)-c(X)&\le U|A|\qquad(X\subseteq S_0,\ |X|\le M/2).\label{eq:small-surplus}
\end{align}
\end{claim}
\begin{proof}
For $|X|\le M/2$, the density hypothesis gives
$e_F(X)+b(X)\le e_F(X\cup A)\le U(|X|+|A|)$.
Since $c(X)\ge U|X|-b(X)$, this proves~\eqref{eq:small-surplus}.

Partition the vertices with $c(v)>U-b(v)$ into at most $4s/M$
sets $X$ of size at most $M/2$.
On each set, $c(X)=\eps U|X|$, so the density bound gives
$c(X)+b(X)-U|X|\le\eps U|X|+U|A|$.
At every other vertex, $c(v)+b(v)=U$.
Summing, we obtain
$c(S_0)+b(S_0)-U|S_0|\le\eps Us+4Us|A|/M\le2\eta Us$.
Since $e_F(A)\le U|A|$ and
$e_F(S)=e_F(S_0)+b(S_0)+e_F(A)$,
this proves~\eqref{eq:initial-surplus}.
\end{proof}

In Lemma~\ref{lem:comparison}, use the three vectors $\one,c,d$
and the matrix $P$ on $S_0$, together with $R$ when $s\le2M$, where
\[
P(v,u)=\frac{\one_{\{vu\in E(F)\}}}{d(v)},
\qquad R(v,u)=\frac{d(u)\one_{\{u\in N_Q[v]\}}}{100pUs}.
\]
We use $P$ to compare edge counts in $F[S_0]$ and $R$ to compare
degree sums in closed $Q$-neighbourhoods.
Both satisfy~\eqref{eq:matrix-conditions}:
for $P$ this follows from $d(v)\ge U$, and for $R$
from Claim~\ref{cl:prepared-set}.

\smallskip\noindent\textbf{2. Deleting vertices and extending paths.}
Start with $S_0$. At stage $j$, write $\rho=\rho_j$.
Count each remaining edge with weight $\rho^{-2}$ and
subtract $c(v)/\rho$ for each remaining vertex $v$.
For a remaining set $V$, put
$\Phi(V,j)=e_F(V)/\rho_j^2-c(V)/\rho_j$.
An edge has one factor $\rho_j^{-1}$ per endpoint,
and a vertex cost has one such factor.
We track the sum of $\Phi(V,j)$ over the remaining sets.

Repeatedly apply the first available rule to the remaining sets:
\begin{enumerate}[(i)]
\item Remove $V$ if $|V|\le\rho M/8$.
\item Remove a vertex $v\in V$ if $d_{F[V]}(v)\le\rho c(v)$.
\item Split $V$ into $X$ and $V\setminus X$ if $0<|X|\le|V|/2$
and $e_F(X,V\setminus X)<|X|/k^2$.
\end{enumerate}
Stop if no set remains. When no rule applies, call the remaining sets
\emph{active}.
Every active set satisfies
\begin{equation}\label{eq:active}
|V|>\rho M/8,\qquad
\delta(F[V])>\rho\eps U\ge\eps^2U>3,\qquad
2e_F(V)>\rho c(V).
\end{equation}
Since $\eps M_0/8\ge N/k^2$, each active set induces a walk graph.
At stage $0$, start with one edge in each active set.
At later stages, each part of a split inherits the current path.

If an active set remains at stage $J-1$, stop: by
Lemma~\ref{lem:walk}, its path can be closed into the desired cycle.
Otherwise, to use the edge-loss estimate in that lemma,
we check~\eqref{eq:excess} for every active set.
If any set fails this check, remove all remaining sets and stop.
If all sets pass, perform an independent random extension round
in each active set, pass to stage $j+1$, and repeat the deterministic rules.

Call an outcome \emph{good} if all comparisons in
Lemma~\ref{lem:comparison} hold throughout the procedure;
this has probability $1-o_k(1)$.
We show that every active set satisfies~\eqref{eq:excess}
on every good outcome.
Let $\Phi_{\mathrm{fin}}$ be the sum of $\Phi(V,j)$ over
the sets remaining when the process stops, taken to be zero
if no set remains.
By~\eqref{eq:initial-surplus}, the initial sum is greater than $18\eta Us$.
We will bound its expected decrease to show that
$\mathbb E\Phi_{\mathrm{fin}}>0$.
This will ensure that with positive probability an active set
remains at stage $J-1$.

\smallskip\noindent\textbf{3. Bounding neighbourhood weights.}
For $s\le2M$, we first bound the vertex costs
and the degree sums in closed neighbourhoods.
Fix a stage $j$ and write $\rho=\rho_j$ and $\omega$ for the vertex weights.
To bound degrees in an active set, put $q=\omega\circ P\omega$,
where $\circ$ means coordinatewise
multiplication.
For $v\in V$, each neighbour of $v$ in $F[V]$ contributes
$1/(\rho d(v))$ to $(P\omega)(v)$.
Thus $d(v)q(v)\ge d_{F[V]}(v)/\rho^2$.

\begin{claim}\label{cl:small-scale-weights}
Suppose $s\le2M$ and the outcome is good.
For every active set $V$, $c(V)\ge U|V|/2$.
Moreover,
$\|(Rq-\one)_+\|_d=O(\eps^{-2}\sqrt s)+o_k(\sqrt N)$.
\end{claim}
\begin{proof}
Apply Lemma~\ref{lem:comparison} to $\omega$ and let $x=\one_X$
be the resulting indicator vector.
Since $c\le U\one$, the scalar comparisons give
\[
\frac{U|V|-c(V)}{\rho}
\le\langle U\one-c,\omega\rangle
=U|X|-c(X)+o_k(N)\le b(X)+o_k(N).
\]
By~\eqref{eq:host-cut} and Claim~\ref{cl:prepared-set},
$b(X)\le(2p|A|+5\log k)s+5|A|\log k\le12M\log k$.
As $|V|/\rho>M/8$ and $U\ge2000\log k$,
we obtain $c(V)\ge U|V|/2$.

For $T=P,R$, $Tx\le\one$ and
$\|\omega-x\|_d\le2\eps^{-1}\sqrt{Us}$.
Thus~\eqref{eq:comparison} gives
\begin{equation}\label{eq:walk-weight-excess}
\|(T\omega-\one)_+\|_d
\le\|T(\omega-x)\|_d
=O(\eps^{-1}\sqrt s)+o_k(\sqrt N).
\end{equation}
Since $q\le\omega+\eps^{-1}(P\omega-\one)_+$ and
$R$ has nonnegative entries and does not increase the $d$-norm,
$\|(Rq-\one)_+\|_d
\le\|(R\omega-\one)_+\|_d+\eps^{-1}\|(P\omega-\one)_+\|_d
=O(\eps^{-2}\sqrt s)+o_k(\sqrt N)$.
\end{proof}

\begin{claim}\label{cl:neighbourhoods}
On every good outcome, each active set satisfies the bound on
neighbourhood weights~\eqref{eq:excess}.
\end{claim}
\begin{proof}
Fix an active set $V$ and put $\mu=\mu_V$.
If $s>2M$, then $s\le pM^2/(\log k)^2$ by~\eqref{eq:scale}.
Claim~\ref{cl:prepared-set} and~\eqref{eq:active} give
\[
\|\mu\|_\infty
\le\frac{8Us/(\eps^2M)}{\eps\rho U|V|}
\le64\eps^{-5}\frac{s}{M^2}
\le\frac{p\eps^4}{10\log k}.
\]
Let $\mu'$ equal $\mu$ on vertices with
$\mu(N_Q[v])>10^4p$ and zero elsewhere.
By~\eqref{eq:host-cut},
$\mu'^\top(I+A_Q)\mu
\le2p\|\mu'\|_1+10(\log k)\|\mu\|_\infty$.
Subtracting $10^4p\|\mu'\|_1$ proves~\eqref{eq:excess}.

If $s\le2M$, Claim~\ref{cl:small-scale-weights} and~\eqref{eq:active}
give $2e_F(V)>\rho^2Us/32$.
Hence
$\mu(v)\le32d(v)q(v)/(Us)\le32\eps^{-2}d(v)/(Us)$,
and $\mu(N_Q[v])\le3200p(Rq)(v)$.
Using $(t-3)_+\le(t-1)_+^2$ and
Claim~\ref{cl:small-scale-weights}, we obtain
\[
\sum_{v\in V}\mu(v)(\mu(N_Q[v])-10^4p)_+
\le O\left(\frac{p\eps^{-2}}{Us}\right)\|(Rq-\one)_+\|_d^2
=O\left(\frac{p\eps^{-6}}U\right)+o_k(p)
\le p\eps^4.
\]
The last inequalities in the two cases use
$\eps^{-9}/\log k=o(1)$ and $\eps^{-10}/U=o(1)$, respectively.
\end{proof}

\smallskip\noindent\textbf{4. Counting the lost edges.}
We first bound the decrease of $\Phi$ during random rounds.

\begin{claim}\label{cl:random-loss}
The expected total decrease of $\Phi$ during random rounds
is at most $\eps Us$.
\end{claim}
\begin{proof}
Condition on the history at stage $j$.
For an active set $V$, let $V'$ remain after the random deletion.
Each vertex survives with probability at most
$1-r=\rho_{j+1}/\rho_j$, so
$\mathbb E[c(V')/\rho_{j+1}]\le c(V)/\rho_j$.
Every executed round passes~\eqref{eq:excess}.
Lemma~\ref{lem:walk} therefore gives
$\mathbb E e_F(V')\ge(1-2r-20ph\eps^4)e_F(V)-O_k(\log N)$.
The expected decrease of $\Phi(V,j)$ is at most
$(r^2+20ph\eps^4)e_F(V)/\rho_{j+1}^2+O_k(\log N)$.
Since $\rho_{j+1}\ge\eps$ and $r^2=o_k(ph\eps^4)$,
summing over the at most $2k^2$ active sets gives
$O(ph\eps^2)e_F(S)+O_k(\log N)$ per round.
Over at most $J$ rounds, the total is
$O(np\eps^2)e_F(S)+o_k(N)\le\eps Us$,
using $Jh\le n$, $J\log N=o_k(N)$, $e_F(S)\le2Us$
and $np\eps=o(1)$.
\end{proof}

To bound the deterministic decrease, group the sets removed by
rule~(i) in order of removal. Write $\omega$ for the final weights,
so a set $V$ removed at stage $j$ has total weight
$|V|/\rho_j\le M/8$.
Start a new group when the current group first has weight at least $M/4$.
Each group then has weight at most $3M/8$, and all but the last
have weight at least $M/4$.
There are at most $1+4\omega(S_0)/M=O_k(1)$ groups.
As $\mathbb E\omega(S_0)\le s$ and $s>M$, their expected number
is at most $5s/M$.

On good outcomes, the comparison lemma gives a set of size at most
$M/2$ for each group. We will apply~\eqref{eq:small-surplus} to this set.
For each group, let $y$ be the restriction of $\omega$
to its vertices, extended by zero elsewhere.

\begin{claim}\label{cl:small-set-loss}
On a good outcome, a group with weight vector $y$
contributes at most
$U|A|+O(U^{-1/2})\|y\|_d^2+o_k(N)$
to the decrease of $\Phi$.
\end{claim}
\begin{proof}
The decrease from this group is at most
$y^\top A_{F[S_0]}y/2-c^\top y$;
the first term also counts edges between removed sets in the group.
Apply Lemma~\ref{lem:comparison} to $y$ and let $x=\one_X$
be the resulting indicator vector.
Then $|X|=y(S_0)+o_k(N)\le M/2$ and
$c^\top x=c^\top y+o_k(N)$.
Since every positive coordinate of $y$ is at least one,
$\|x\|_d^2=\langle d,x\rangle
=\langle d,y\rangle+o_k(N)\le\|y\|_d^2+o_k(N)$.
By the definition of $P$ and~\eqref{eq:comparison},
\[
\begin{aligned}
y^\top A_{F[S_0]}y-x^\top A_{F[S_0]}x
&=\langle y+x,P(y-x)\rangle_d\\
&\le\|y+x\|_d\bigl(4U^{-1/2}\|y-x\|_d+o_k(\sqrt N)\bigr)\\
&=O(U^{-1/2})\|y\|_d^2+o_k(N).
\end{aligned}
\]
Equation~\eqref{eq:small-surplus} gives $e_F(X)-c(X)\le U|A|$,
proving the claim.
\end{proof}

\begin{claim}\label{cl:deterministic-loss}
The expected total decrease of $\Phi$ during deterministic operations
is at most $2\eta Us$.
\end{claim}
\begin{proof}
Under rule~(ii), the decrease is
$(d_{F[V]}(v)-\rho c(v))/\rho^2\le0$.
For a split under rule~(iii), divide the decrease equally among
the vertices of the smaller part. Each receives at most
$1/(k\rho)^2\le\eps^2$.
Whenever a vertex lies in the smaller part of a split, its new set
has at most half the vertices of its old set.
Sets of size at most $N/k^2$ are removed before they can be split.
Thus each vertex is charged $O(\log k)$ times,
for a total of $O(\eps^2s\log k)$.

On good outcomes, sum Claim~\ref{cl:small-set-loss} over the groups.
The groups are vertex-disjoint, so
$\sum_{\text{groups}}\|y\|_d^2
\le\eps^{-2}\sum_{v\in S}d(v)\le4\eps^{-2}Us$.
Their expected number is at most $5s/M$, and $|A|\le\eta M/4$.
Including the split losses, good outcomes contribute at most
$\frac54\eta Us+O(\eps^{-2}\sqrt U\,s+\eps^2s\log k)+o_k(N)$
to the expected decrease.
By Claim~\ref{cl:neighbourhoods}, the check~\eqref{eq:excess}
never causes the process to stop on a good outcome.
On other outcomes, the deterministic decrease, including any removals
upon a failed check, is at most $\eps^{-2}e_F(S)=O_k(N)$:
each edge is counted at most once and all subtracted vertex costs
are nonnegative.
These outcomes have probability $o_k(1)$.
The claim follows since
$\eps^{-2}/\sqrt U=o(\eps)$ and $\eps^2\log k/U=o(\eps)$.
\end{proof}

By~\eqref{eq:initial-surplus} and Claims~\ref{cl:random-loss}
and~\ref{cl:deterministic-loss}, we obtain
\[
\mathbb E\Phi_{\mathrm{fin}}
\ge e_F(S_0)-c(S_0)-(\eps+2\eta)Us
>18\eta Us-(\eps+2\eta)Us>0.
\]
Hence there is an outcome with $\Phi_{\mathrm{fin}}>0$.
Since the sum is zero if no set remains, an active set
must have reached stage $J-1$ in this outcome.
By Lemma~\ref{lem:walk}, we can close its path to obtain
a $C_n$ in $F[S_0]$ induced in $Q$, since the entire path
construction takes place in $F[S_0]$.
This proves the lemma.
\end{proof}

\subsection{Completing the upper bound}

We now find a set satisfying the conditions of Lemma~\ref{lem:growth}
in a largest colour class of any $k$-edge-colouring of $Q$.

\begin{proof}[Proof of the upper bound of Theorem~\ref{thm:main}]
Let $Q$ be the graph given by Lemma~\ref{lem:host}, with
$e(Q)\le ND=O(nk^2(\log k)^2/\log\log k)$.
Observe that it suffices to prove the upper bound for even cycles and we may assume that
$k$ is sufficiently large.

Given a $k$-edge-colouring of $Q$, let $F$ be the spanning
subgraph formed by a largest colour class.
By~\eqref{eq:host-cut}, every $X\subseteq V(Q)$ with $|X|\le M_0$
satisfies
$e_F(X)\le2000(\log k)|X|$.
Put $U_0=2000\log k$ and, starting with $(M_0,U_0)$,
define successive pairs $(M_{i+1},U_{i+1})$ by
$M_{i+1}=M'$ and $U_{i+1}=(1+20\eta)U_i$, where
$M'$ and $\eta$ are given by~\eqref{eq:scale} with $M=M_i$.
Stop at the first index $t$ with $M_t=2N$.

By~\eqref{eq:scale}, for every $i<t-1$,
\[
\frac{pM_{i+1}}{(\log k)^2}
=\max\left\{\frac{2pM_i}{(\log k)^2},
\left(\frac{pM_i}{(\log k)^2}\right)^2\right\}.
\]
Thus $pM_i/(\log k)^2$ doubles until it exceeds two
and is squared thereafter.
It starts at $1000/\log k$ and never exceeds
$2D/(\log k)^2$, so $t=O(\log\log k)$.
Since $M_{i+1}\ge2M_i$ for $i<t-1$,
$\sum_{i=0}^{t-1}\log k/(pM_i)\le2/1000$.
Thus, by the choice of $\eps$,
$U_t/U_0\le\exp(0.04+O(\eps\log\log k))<2$.
In particular, $2000\log k\le U_i\le4000\log k$ for every $i\le t$.

Since $F$ is a largest colour class,
$e(F)\ge e(Q)/k>8000N\log k\ge U_t|V(Q)|$.
Hence there is a first index $i\ge1$ for which some set
$S\subseteq V(Q)$ with $|S|\le M_i$ satisfies $e_F(S)>U_i|S|$.
By the choice of $i$, we have $e_F(X)\le U_{i-1}|X|$
whenever $|X|\le M_{i-1}$.
Applying Lemma~\ref{lem:growth} with $M=M_{i-1}$ and $U=U_{i-1}$
gives a $C_n$ in $F[S]$ induced in $Q$, as desired.

\end{proof}

\noindent{\bf\large Acknowledgements}
\vskip 2mm

This research was supported by the National Key R\&D Program of China
under grant number 2023YFA1010202 and the NSFC under grant number 12401447.

For the upper bound, the authors first obtained a bound of
$O(k^5)n$ using their own ideas based on Liu--Montgomery expanders,
with assistance from GPT-5.6.
The authors then asked GPT-6.2 to investigate the lower bound,
which led to the lower bound presented in this paper.
Believing this bound to be of the correct order, the authors
asked GPT-6.2 to seek a matching upper bound.
After two weeks of attempts, GPT-6.2 produced a proof of
the matching upper bound.
The authors carefully checked all the proofs and rewrote the paper
based on their own understanding.

\appendix

\section{Proof of Lemma~\ref{lem:nbmix}}\label{app:nbmix}

\begin{proof}
Write $P=P_W$ and give real functions on directed edges the usual
Euclidean inner product. For a matrix $A$, write
$\|A\|_2=\max_{\|f\|_2=1}\|Af\|_2$. Let $\mathcal H$ consist of the functions whose
sums are zero on each class of directed edges, where the classes are
determined by the part containing the initial vertex.
The matrix $P$ swaps the indicator functions of the two classes and
preserves $\mathcal H$. We therefore prove the following contraction.

\begin{claim*}
There exists $0<q<1$, depending only on $\lambda,D_1$, such that
$\|P^2f\|_2\le q\|f\|_2$ for every $f\in\mathcal H$.
\end{claim*}

\begin{proof}
Let $(Rf)(u,v)=f(v,u)$, and let $\Pi$ be the orthogonal projection
onto functions depending only on the initial vertex. Explicitly,
$(\Pi f)(u,v)=d_W(u)^{-1}\sum_{w\in N_W(u)}f(u,w)$.
Put $K=R\Pi$ and $B=2P-K$. Both preserve $\mathcal H$, and
$P=(K+B)/2$.

Since reversal preserves the Euclidean norm, $\|K\|_2\le1$.
On the edges leaving a vertex $v$, the matrix $RP$ averages over all
other edges leaving $v$, so its eigenvalues are $1$ and
$-1/(d_W(v)-1)$. Thus $RB=2RP-\Pi$ has eigenvalues $1$ and
$-2/(d_W(v)-1)$ on this block. As $d_W(v)\ge3$, we obtain
$\|B\|_2=\|RB\|_2\le1$.

On functions depending only on the initial vertex, $\Pi R\Pi$ is the
ordinary random-walk matrix of $W$. The induced inner product on vertex
functions is $\sum_{v\in V(W)}d_W(v)g_1(v)g_2(v)$.
The cut assumption and the degree bound give conductance at least
$\lambda/D_1$. By Cheeger's inequality~\cite[Theorem~13.10]{LPW}
and symmetry of the bipartite spectrum, all eigenvalues except $1,-1$
have absolute value at most $1-\varepsilon$, for some
$0<\varepsilon=\varepsilon(\lambda,D_1)<1$.
For $f\in\mathcal H$, the vertex function $\Pi f$ is orthogonal to
the eigenvectors for $1$ and $-1$. Hence
$\|\Pi R\Pi f\|_2\le(1-\varepsilon)\|\Pi f\|_2
\le(1-\varepsilon)\|f\|_2$, and the same bound holds for
$K^2f=R\Pi R\Pi f$.
Consequently,
\[
\|P^2f\|_2
\le\frac{\|K^2f\|_2+\|KBf\|_2+\|BKf\|_2+\|B^2f\|_2}{4}
\le(1-\varepsilon/4)\|f\|_2,
\]
proving the claim with $q=1-\varepsilon/4$.
\end{proof}

Fix compatible $e,f,t$ and put $m=e(W)$. Each class has $m$ directed edges.
Subtract from $\one_{\{f\}}$ the vector equal to $1/m$ on the class
of $f$ and zero on the other class. The difference lies in $\mathcal H$
and has norm at most one. Applying the claim and using $\|P\|_2\le1$,
we obtain
$|P^t(e,f)-1/m|\le q^{\lfloor t/2\rfloor}\le1/(N^3m)$,
where the last inequality follows from $m\le D_1N$ and $t\ge C\log N$
for a sufficiently large $C=C(D_1,\lambda)$.
\end{proof}

\begin{thebibliography}{99}
\small\raggedright

\bibitem{Anantharaman}
N.~Anantharaman, Some relations between the spectra of simple
and non-backtracking random walks, arXiv:1703.03852 (2017).

\bibitem{Beck}
J.~Beck, On size Ramsey number of paths, trees, and circuits. I,
\emph{J. Graph Theory} \textbf{7} (1983), 115--129.

\bibitem{BLS}
C.~Beke, A.~Li and J.~Sahasrabudhe,
The multicolour size Ramsey number of a path,
arXiv:2511.16656v2 (2026).

\bibitem{BDS}
D.~Brada\v{c}, N.~Dragani\'c and B.~Sudakov,
Effective bounds for induced size--Ramsey numbers of cycles,
\emph{Combinatorica} \textbf{44} (2024), 1011--1039.

\bibitem{Deuber}
W.~Deuber, Generalizations of Ramsey's theorem,
\emph{Infinite and Finite Sets},
Colloq. Math. Soc. J\'anos Bolyai \textbf{10},
North-Holland, Amsterdam, 1975, 323--332.

\bibitem{DGK}
N.~Dragani\'c, S.~Glock and M.~Krivelevich,
Short proofs for long induced paths,
\emph{Combin. Probab. Comput.} \textbf{31} (2022), 870--878.

\bibitem{DK}
N.~Dragani\'c and P.~Keevash,
Long induced paths in expanders,
\emph{Combin. Probab. Comput.} \textbf{34} (2025), 276--282.

\bibitem{DP}
A.~Dudek and P.~Pra{\l}at,
On some multicolor Ramsey properties of random graphs,
\emph{SIAM J. Discrete Math.} \textbf{31} (2017), 2079--2092.

\bibitem{DPnote}
A.~Dudek and P.~Pra{\l}at,
Note on the multicolour size-Ramsey number for paths,
\emph{Electron. J. Combin.} \textbf{25} (2018), P3.35.

\bibitem{EFRS}
P.~Erd\H{o}s, R.~J.~Faudree, C.~C.~Rousseau and R.~H.~Schelp,
The size Ramsey number,
\emph{Period. Math. Hungar.} \textbf{9} (1978), 145--161.

\bibitem{EHP}
P.~Erd\H{o}s, A.~Hajnal and L.~P\'osa,
Strong embeddings of graphs into colored graphs,
\emph{Infinite and Finite Sets},
Colloq. Math. Soc. J\'anos Bolyai \textbf{10},
North-Holland, Amsterdam, 1975, 585--595.

\bibitem{GH}
A.~Gir\~ao and E.~Hurley,
Embedding induced trees in sparse expanding graphs,
arXiv:2406.04260v1 (2024).

\bibitem{HKL}
P.~E.~Haxell, Y.~Kohayakawa and T.~\L uczak,
The induced size--Ramsey number of cycles,
\emph{Combin. Probab. Comput.} \textbf{4} (1995), 217--239.

\bibitem{Hoeffding}
W.~Hoeffding,
Probability inequalities for sums of bounded random variables,
\emph{J. Amer. Statist. Assoc.} \textbf{58} (1963), 13--30.

\bibitem{JKM}
R.~Javadi, F.~Khoeini, G.~R.~Omidi and A.~Pokrovskiy,
On the size-Ramsey number of cycles,
\emph{Combin. Probab. Comput.} \textbf{28} (2019), 871--880.

\bibitem{JM}
R.~Javadi and M.~Miralaei,
The multicolor size-Ramsey numbers of cycles,
\emph{J. Combin. Theory Ser. B} \textbf{158} (2023), 264--285.

\bibitem{Krivelevich}
M.~Krivelevich,
Long cycles in locally expanding graphs, with applications,
\emph{Combinatorica} \textbf{39} (2019), 135--151.

\bibitem{LPW}
D.~A.~Levin and Y.~Peres, with contributions by E.~L.~Wilmer,
\emph{Markov Chains and Mixing Times},
2nd ed., American Mathematical Society, Providence, RI, 2017.

\bibitem{Lovasz}
L.~Lov\'asz, Random walks on graphs: A survey,
\emph{Combinatorics, Paul Erd\H{o}s is Eighty},
Vol.~2, J\'anos Bolyai Mathematical Society,
Budapest, 1993, 1--46.

\bibitem{Rodl}
V.~R\"odl,
The dimension of a graph and generalized Ramsey theorems,
Master's thesis, Charles University, 1973.

\bibitem{WW}
L.~Wang and X.~Wang,
The multicolour size--Ramsey number of an even cycle,
arXiv:2608.30481v2 (2026).

\bibitem{WWodd}
L.~Wang and X.~Wang,
Induced size--Ramsey numbers of odd cycles via spread measures,
manuscript.

\end{thebibliography}
\end{document}